\documentclass[11pt]{amsart}

\usepackage{palatino}
\usepackage{amsfonts}
\usepackage{amssymb}
\usepackage{amscd}
\usepackage{xypic}
\usepackage{graphicx}
\usepackage{float}
\usepackage{tikz-cd}

\usepackage{amsmath}
\usepackage{mathrsfs}
\usepackage{epstopdf}

\newtheorem{theorem}{Theorem}[section]
\newtheorem{proposition}[theorem]{Proposition}
\newtheorem{corollary}[theorem]{Corollary}
\newtheorem{lemma}[theorem]{Lemma}
\theoremstyle{definition}
\newtheorem{definition}[theorem]{Definition}

\newtheorem{conjecture/question}[theorem]{Conjecture/Question}

\newtheorem{remark/definition}[theorem]{Remark/Definition}
\newtheorem{terminology/notation}[theorem]{Terminology/Notation}

\def\PP{{\textbf P}}

\def\OO{\mathcal{O}}

\def\cD{\mathcal{D}}
\def\cB{\mathcal{B}}
\def\cA{\mathcal{A}}

\def\cM{\mathcal{M}}

\def\Pic0{{\rm Pic}^0(X)}

\def\mm{\overline{\mathcal{M}}}

\def\sem{\textbf{M}}

\def\rem{\overline{\textbf{M}}}

\def\dd2{\overline{\mathfrak{D}}_{\mathrm{rk}2}}

\begin{document}
\title{The covering genus of the moduli space of curves}
\author[G. Farkas]{Gavril Farkas}

\address{Humboldt-Universit\"at zu Berlin, Institut f\"ur Mathematik,  Unter den Linden 6
\hfill \newline\texttt{}
 \indent 10099 Berlin, Germany} \email{{\tt farkas@math.hu-berlin.de}}

\begin{abstract}
Harris and Mumford famously showed that the moduli space $\mm_g$ of curves of large genus $g$ is a variety of general type. In particular, there is no rational curve passing through a general point of $\mm_g$, that is, the covering genus of $\mm_g$ is positive. We prove a quantitative strengthening of this result and show that the minimal genus of a curve passing through a general point of $\mm_g$ tends asymptotically to $g$, that is, 
$$\mathrm{liminf}_{g\rightarrow \infty} \frac{\mathrm{cov.gen}(\mm_g)}{g}\geq 1.$$
 Viewed in terms of variations of Hodge structures, our result is complementary to the results of Landesman and Litt on geometric local systems on very general curves.
\end{abstract}
\maketitle

\vskip 5pt

\section{Introduction}

Severi \cite{Sev} showed that the moduli space $\cM_g$ of algebraic curves is unirational for $g\leq 10$ and conjectured that the same result should hold for every $g$. In a series of landmark papers \cite{HM}, \cite{H}, \cite{EH} Harris, Mumford and Eisenbud maximally disproved this conjecture by showing that $\mm_g$ is of general type for $g\geq 24$. Recently it has been showed in \cite{FJP} that also $\mm_{22}$ and $\mm_{23}$ are of general type. In particular, $\mm_g$ is not uniruled for $g\geq 22$, therefore there is no rational curve passing through a general point of $\mm_g$. On the other hand it is known that $\mm_g$ is unirational, or at least uniruled for all $g\leq 16$, see \cite{Ve}, \cite{BV},\cite{Ser}, \cite{CR1}, \cite{CR2},  \cite{FV}.

\vskip 4pt

It has been a long-standing problem to find a quantitative version of the result of Harris and Mumford and establish a lower bound for the genus of a curve passing through a general point of $\mm_g$. To use the terminology of \cite{LM},  for a complex projective variety  $X$ we define its  \emph{covering genus} $\mathrm{cov.gen}(X)$ as being the smallest integer $h \geq 0$
such that for a general point $x \in X$ there exists a non-constant map  $f\colon B \rightarrow X$ from a smooth curve $B$ of  genus $h$, such that $x\in \mbox{Im}(f)$. Our problem is then equivalent to finding a lower bound for $\mathrm{cov.gen}(\mm_g)$. 

\vskip 4pt

In the 2006 survey \cite{F}, largely inspired by ideas in the paper \cite{HT}, I conjectured  a \emph{logarithmic} lower bound $\mathrm{cov.gen}(\mm_g)>C \ \mbox{log}(g)$, for $g\gg 0$ and for a constant $C$ independent of $g$, see \cite[Question 4.4]{F}. The question of bounding $\mathrm{cov.gen}(\mm_g)$ from below is then independently asked in \cite[Problem 4.4]{BPELU}.   We establish in this paper a \emph{linear} lower bound on the covering genus of $\mm_g$:

\begin{theorem}\label{thm:main}
For $g\geq 140$, the following inequality holds: 
$$\mathrm{cov.gen}(\mm_g)\geq \frac{3g+439}{443}.$$
\end{theorem}

The proof of Theorem \ref{thm:main} uses the geometry of the Brill-Noether respectively of the Gieseker-Petri divisors on $\mm_g$ considered in \cite{HM} and \cite{EH} having slopes slightly larger than $6$.  A more precise lower bound for $\mathrm{cov.gen}(\mm_g)$ can be obtained in terms of the \emph{slope} of the moduli space $\mm_g$. Recall that the \emph{slope} of an effective divisor $D$ on $\mm_g$ not containing any of the boundary divisors $\Delta_i$ in its support is defined as the quantity $s(D):=a/\mathrm{min}_i\ b_i$, where $[D]=a\lambda-b_0\delta_0-\cdots -b_{\lfloor \frac{g}{2}\rfloor} \delta_{\lfloor \frac{g}{2}\rfloor}\in CH^1(\mm_g)$, where $\lambda$ is the Hodge class and $\delta_i=[\Delta_i]$, for $i=0, \ldots, \lfloor \frac{g}{2}\rfloor$,  with $$\mm_g\setminus \cM_g=\Delta=\Delta_0\cup \ldots \cup \Delta_{\lfloor\frac{g}{2}\rfloor}.$$   We define the slope of $\mm_g$, by  $s(\mm_g):=\mbox{inf}\bigl\{s(D): D\in \mathrm{Eff}(\mm_g)\bigr\}$. The proof of Theorem \ref{thm:main} provides a lower bound for $\mathrm{cov.gen}(\mm_g)$ in terms of $s(\mm_g)$. 

A few days ago, when this paper has been all but written, I became aware of the exciting preprint of Bakker and Grushevsky \cite{BG}, in which is it shown that there exists positive constants $C_1$ and $C_2$, such that 
$$\frac{C_1}{\bigl(\mathrm{log}\ g\bigr)^2}\leq s(\mm_g)\leq \frac{C_2}{\bigl(\mathrm{log}\ g\bigr)^2}.$$ Combining \cite{BG} with the estimates in the proof of Theorem \ref{thm:main}, we obtain the following result, which can be regarded as an asymptotic strengthening of Theorem \ref{thm:main}:

\begin{theorem}\label{thm:ascov}
One has the following estimate for the asymptotic covering genus of $\mm_g$
$$\mathrm{liminf}_{g\rightarrow \infty} \frac{\mathrm{cov.gen}(\mm_g)}{g}\geq 1.$$
More precisely,  there exists a constant $\alpha>0$, such that for all $g\gg 0$, 
$$\mathrm{cov.gen}(\mm_g)\geq g\Bigl(1-\frac{\alpha}{\mathrm{log} \ g}\Bigr).$$
\end{theorem} 

Theorem \ref{thm:ascov} complements the work of Landesman and Litt \cite[Corollary 1.2.8]{LL} on geometric local systems on very general curves. They show that a non-isotrivial family of smooth curves of genus $g$ over an open subset $B\setminus Z$ of a very general pointed curve $(B,Z)$ satisfies
the inequality 
$$g\geq\sqrt{g(B)+1}.$$
It is asked in \cite{LL} whether the genus of the fibres must grow linearly with $g(B)$.  We consider the complementary situation, when the fibres, rather than the base, are general. Theorem \ref{thm:ascov} implies that if such a family contains a very general curve of genus $g$, then
$$
g(B)\geq \bigl(1-o(1)\bigr) g,
$$
 independently of the number and position of the degeneration points. Theorem \ref{thm:ascov} can also be compared to Brunebarbe's result \cite{Br}, see also\cite{AVA}, who proved that the covering genus of high level covers of both $\mm_g$ and $\overline{\cA}_g$ is unbounded as the level grows. These results concern increasing hyperbolicity of moduli as the level grows. Our Theorems \ref{thm:main} and \ref{thm:ascov} establish increasing hyperbolicity in a very precise sense as $g$ grows, \emph{without} imposing any level structure.

\vskip 4pt

\subsection{Non-uniruled subvarieties of $\mm_g$.}

Weissauer \cite{Wei} proved the remarkable result that for $g\geq 13$, every subvariety of codimension at most $g-13$ in the moduli space $\cA_g$ of principally polarized abelian varieties of dimension $g$ is of general type. Inspired by this, in the 2006 survey \cite[Question 4.5]{F}, I  asked whether there is a similar result for $\mm_g$ as well. Note that \cite{Wei} has been recently imporoved by Cadorel \cite{Cad}. Castorena and Ciliberto \cite{CC} asked in 2011 what is for large $g$ the maximal dimension of a uniruled/unirational subvariety of $\mm_g$. Interestingly, they attribute the question to Schreyer. A closely related circle of questions, concerning the deformation theory of rational curves in $\mm_g$ and the realization of curves as members of moving linear systems on surfaces, was investigated by Sernesi \cite{Ser2}.  We establish in this paper the following result:   

\begin{theorem}\label{thm:codr}
Let $Z\subseteq \mm_g$ be an irreducible subvariety of codimension $r$ intersecting $\cM_g$ and satisfying $g\geq 1250r+1$. Then 
$$\mathrm{cov.gen}(Z)\geq 1+\frac{3g-4-r}{2003}.$$
\end{theorem}

As a consequence, we bound the dimension of uniruled subvarieties of $\mm_g$.

\begin{corollary}\label{thm:uniruled}
Assume $g\geq 1250$. If $Z\subseteq \mm_g$ is a uniruled subvariety intersecting $\cM_g$, then
$$\mathrm{dim}(Z)\leq 3g-4-\Bigl\lfloor \frac{g-1}{1250}\Bigr\rfloor.$$
\end{corollary} 

\vskip 3pt

It is clear that with more effort, the dimensional bound on Corollary \ref{thm:uniruled} could be significantly improved. To our knowledge, in terms of a uniform construction which works for every $g$, the largest uniruled subvariety of $\mm_g$ is the pentagonal locus $\mm_{g,5}^1$, which has dimension $2g+5$. See \cite{AC}, for a classical proof that $\mm_{g,5}^1$ is unirational.

\vskip 5pt

The lower bound for $\mathrm{cov.gen}(\mm_g)$ in Theorems \ref{thm:main} and \ref{thm:ascov} combines two ingredients. Suppose we start with a non-constant map $f\colon B\rightarrow \mm_g$ from a smooth projective curve $B$ of genus $g(B)$ passing through a general point of $\mm_g$, in particular $\mbox{Im}(f)\nsubseteq \Delta$. In general $f$ is not the moduli map of an actual family of stable curves of genus $g$. Instead,  one has to make a finite base change and apply the Stable Reduction Theorem. If $\sem_g$ denotes the moduli stack of smooth curves of genus $g$, we denote by 
\begin{equation}\label{eq:sigma_f}
\Sigma(f):=\bigl\{b\in B: f \mbox{ does not admit a lift to } \sem_g \mbox{ around the point }  \ b\bigr\}. 
\end{equation}

The Stable Reduction Theorem implies the existence of a finite Galois cover 
$$h\colon B'\rightarrow B$$ with Galois group $G=\mbox{Gal}(B'/B)$, for which there exists a $G$-equivariant family of stable curves $\pi\colon X'\rightarrow B'$ such that $f\circ h\colon B'\rightarrow \mm_g$ is equal to the moduli map $m(\pi)\colon B'\rightarrow \mm_g$ of the family $\pi$. Then $\Sigma(f)$ consists of those points $b\in B$ such that $f(b)\in \Delta$, or the action of the stabilizer $G_y$  of a point $y\in h^{-1}(b)$ on the curve $C=\pi^{-1}(y)$ is not trivial. We set $s:=\bigl|\Sigma(f)\bigr|$. On the one hand, from the Arakelov inequality \cite{Ar}, \cite{Vi}, assuming  $f$ moves in a family dominating $\mm_g$, we obtain the inequality 
\begin{equation}\label{eq:arak}
g(B)\geq g-\frac{s+1}{3}.
\end{equation} 

On the other hand, the curve $f(B)$ must intersect non-negatively any effective divisor on $\mm_g$, in particular, when $g$ is such that $g+1$ is composite the Brill-Noether divisor $\mm_{g,d}^r$ defined as the closure of the locus $\cM_{g,d}^r:=\bigl\{[C]\in \cM_g: W^r_d(C)\neq \emptyset\bigr\}$, when the Brill-Noether number $\rho(g,r,d)=g-(r+1)(g-d+r)$ is equal to $-1$, or the Gieseker-Petri divisor $\overline{GP}_{2k,k+1}^1$, for even genus $g=2k$. Furthermore, since $f$ passes through a general point of $\mm_g$, its normal sheaf in generically globally generated, in particular, it has non-negative degree. This fact, translated in a suitable stacky setting compatible with Kodaira-Spencer theory, coupled with a local analysis in terms of the \emph{age} \cite{HM}, \cite{AGV} of the automorphisms of stable curves which is carried out in Propositions \ref{prop:bdry} and \ref{prop:local1} implies the inequality, see Theorem \ref{thm:est4} 
\begin{equation}\label{eq:arak_2}
2g(B)-2\geq \frac{19}{100}\lambda_{B}+\frac{s}{220}\geq \frac{s}{220},
\end{equation}
where $\lambda_{B}:=\mbox{deg}_B f^*(\lambda)$. It is then immediate that combining inequalities (\ref{eq:arak}) and (\ref{eq:arak_2}), Theorem \ref{thm:main} follows.

\vskip 5pt

\noindent {\small {\bf Acknowledgments:} The author was  supported by the Berlin Mathematics Research Center MATH+, by the Einstein Foundation Berlin and by the ERC Advanced Grant SYZYGY (grant No. 834172). }

\section{Stable reduction and Arakelov-Parshin rigidity}

We begin with some preliminaries. We denote by $\rem_g$ the Deligne-Mumford stack of stable curves of genus $g\geq 2$ and by $\mm_g$ its coarse moduli space, thus we have a morphism $\rem_g\rightarrow \mm_g$.

We start with a morphism $f\colon B\rightarrow \mm_g$ from a smooth projective curve $B$ such that $f(B)\cap \cM_g\neq \emptyset$. We set $K:=\mathbb C(B)$ and denote by $f_{\eta}\colon \mbox{Spec}(K)\rightarrow \cM_g$ the corresponding morphism. Then there exists a smooth curve
$$X_K\longrightarrow \mbox{Spec}(K)$$
whose moduli point $[X_K]$ is precisely $\mbox{Im}(f_{\eta})\in \cM_g(K)$.  By the Stable Reduction Theorem \cite{DM}, there exists a finite field extension $K\subseteq K'$ such that if $B'$ is the normalization of $B$ in the field $K'$, then for every point $y\in B'$ there is a stable curve 
$X'_y\longrightarrow \mbox{Spec}(\OO_{B',y})$,
whose generic fibre is precisely $X_{K'}:=X_{K}\times_K K'$. We obtain in this way a family of stable curves 
$$\pi\colon X'\longrightarrow B'$$
whose generic point is $X_{K'}$. We denote by $m_{\pi}\colon B'\rightarrow \mm_g$ the moduli map of $\pi$. The smooth projective curve $B'$ is endowed with a Galois cover 
$$h\colon B'\longrightarrow B$$
with Galois group $G=\mbox{Gal}(K'/K)$. The natural action of $G$ on $X_{K'}$ extends to a unique action of $G$ on $X'\rightarrow B'$. We can summarize the situation as follows:

\begin{proposition}\label{prop:st_red}
Assume  the morphism $f\colon B\rightarrow \mm_g$ is as above. There exists a finite Galois cover $h\colon B'\rightarrow B$ with Galois group $G$ and a $G$-equivariant family of stable curves $\pi\colon X'\rightarrow B'$, such that the following diagram is commutative:
$$\xymatrix@R=3pc@C=4pc{
X'\ar[r]^{\pi} & B'\ar[d]_{h} \ar@{->>}[dr]^{m_{\pi}} & \\
&  B\ar[r]^{f} & \mm_g\\
 }              
$$  
\end{proposition}

Note that for a point $b\in B$ all the curves $\pi^{-1}(y)$, where $y\in h^{-1}(b)$ are isomorphic to one another and $[\pi^{-1}(y)]=f(b)\in \mm_g$. We set $n:=\mbox{deg}(h)$ and for every $y\in B'$ we let 
$$G_y:=\bigl\{\gamma\in G:\gamma(y)=y\bigr\}$$
be the stabilizer of $y$ equipped with an injective morphism $\chi_y\colon G_y\rightarrow GL\bigl(T_y(B')\bigr)\cong \mathbb C^*$, it follows that $G_y$ is a finite cyclic group.  Its order is the ramification index $e_b$ of the cover $h$ over the point $b$. In particular, $h^{-1}(b)$ consists of $\frac{n}{e_b}$ distinct points and we have 
$$
h^*(b)=e_b\sum_{y\in h^{-1}(b)} y.
$$
There is a distinguished generator $\gamma_y$ of $G_y$ such that $\chi_y(\gamma_y)=\mathrm{exp}\bigl(\frac{2\pi i}{e_b}\bigr)$. The family of curves $\pi$ being $G$-equivariant, setting $C:=\pi^{-1}(y)$, it follows that we have an induced morphism 
\begin{equation}\label{eq:induced}
\rho_y\colon G_y\longrightarrow \mathrm{Aut}(C),
\end{equation}
and we set $\sigma_y:=\rho_y(\gamma_y)$. In general $\rho_y$ is neither injective nor surjective. 

\vskip 4pt

\begin{definition}
Given $f\colon B\rightarrow \mm_g$ as above, we denote by $\Sigma_{\mathrm{sing}}(f)$ the locus of those points $b\in B$ such that $f(b)\notin \cM_g$. We denote by $\Sigma_{\mathrm{in}}(f)$ the inertia locus of $f$ consisting of those points  $b\in B$ is such that $\sigma_y\neq \mbox{id}_C$, for a point $y\in h^{-1}(b)$. 
Finally, we set $$\Sigma(f):=\Sigma_{\mathrm{sing}}(f)\cup \Sigma_{\mathrm{in}}(f).$$ 
\end{definition}

Our assumptions imply that $\Sigma(f)$ is finite. Indeed, $f(B)\cap \cM_g\neq \emptyset$ and if the stabilizer $G_y$ acts non-trivially on $C$, then necessarily $b\in B$ is a branch point of $h$.

\subsection{The age of an equivariant vector bundle} Following \cite[\S 1]{HM} and \cite[\S7]{AGV}, we recall the definition of the \emph{age} of a linear automorphism of finite order, which will prove to be important in our analysis. If $V$ is an $r$-dimensional complex vector space, we let
$\sigma\in\mathrm{GL}(V)$ be an automorphism of finite order $m$.
Set $\zeta=\mathrm{exp}\bigl(\frac{2\pi i}{m}\bigr)$ and write the eigenvalues of $\sigma$ as
$\zeta^{a_1},\ldots,\zeta^{a_r}$, where $0\leq a_i<m$.

\begin{definition}\label{def:age}
The \emph{age} of $\sigma\in GL(V)$ is defined to be the quantity
\[
 \operatorname{age}_V(\sigma):=\frac{1}{m}\sum_{i=1}^{r}a_i.
\]
\end{definition}

When $V$ is clear from the context, we drop it from the notation and write $\mathrm{age}(\sigma)$. Keeping the notation from above, if $h\colon B'\rightarrow B$ is a finite Galois cover between smooth curves  with Galois group $G$ and $E$ is a $G$-equivariant vector bundle on $B'$, we have an induced morphism
$\rho_{E,y}\colon G_y \rightarrow GL(E_{y})$ and define the age of $E$ at the point $b\in B$ as 
\begin{equation}\label{eq:age_B}
\mathrm{age}_b(E):=\mathrm{age}\bigl(\rho_{E,y}(\gamma_y)\bigr).
\end{equation}  
Clearly, the definition is independent of the chosen point $y\in h^{-1}(b)$. We  have the following formulas, see also \cite[Theorem 7.2.1]{AGV}
\begin{equation}\label{eq:parabolic}
\mathrm{deg}\ \bigl(h_*E\bigr)^G=\frac{\mathrm{deg}(E)}{n}-\sum_{b\in B} \mathrm{age}_b(E) \ \ \mbox{ and } \ (h_*T_{B'})^G\cong T_B(-R),
\end{equation} 
where $R=\sum_{b\in B} b$ is the reduced branch divisor of $h$.
Clearly, if $\mathrm{age}_b(E)>0$, then necessarily $b$ is a branch point of $h$. These concepts can be defined in the context of twisted curves like in \cite{AGV}, here we prefer however a more traditional approach.  

\subsection{Curves passing through a general point of $\mm_g$}
We now establish the first estimate relating the genus $g(B)$  of the source of the  map $f\colon B\rightarrow \mm_g$ passing through a general point of $\mm_g$. We have the following:

\begin{proposition}\label{prop:arakelov2}
Suppose  $f\colon B\rightarrow \mm_g$ is as above. Setting $s(f):=\bigl|\Sigma(f)\bigr|$, we have that 
$$g(B)\geq g-\frac{s(f)+1}{3}.$$
\end{proposition}
\begin{proof}
Suppose $f$ is part of a covering family of curves of $\mm_g$ in the sense of \cite{LM}. This means there exists a family of smooth curves $q\colon \mathcal{B}\rightarrow T$ parametrized by a variety $T$ and a dominant map $F\colon \cB \rightarrow \mm_g$. For $t\in T$, we set $B_t:=q^{-1}(t)$ and $f_t:=F_{|B_t}\colon B_t\rightarrow \mm_g$. Furthermore, there exists $t_0\in T$, such that with the notation from above, $B_{t_0}=B$ and $f_{t_0}=f$. In particular, $\mbox{dim}(\cB)=\mbox{dim}(T)+1$ and since $F$ is dominant, we obtain $\mbox{dim}(\cB)\geq \mbox{dim}(\mm_g)=3g-3$. If necessary, by shrinking $T$ and by making a finite \'etale base change, we may assume that for each $t\in T$, we have 
$$\bigl|\Sigma(f_t)\bigr|=\bigl|\Sigma(f)\bigr|=:s$$
and there exist sections $\sigma_i\colon T\rightarrow \cB$ for $i=1, \ldots, s$, such that $\Sigma(f_t)=\sigma_1(t)+\cdots+\sigma_s(t)$.  
We consider the map 
$$\Phi\colon \cB \longrightarrow \cM_{g(B), s},  \ \mbox{ given by } \  \Phi(z):=\bigl[B_{q(z)}, \  \sigma_1\bigl(q(z)\bigr)+\cdots+ \sigma_s\bigl(q(z)\bigr)\bigr].$$
We let $\mathcal{W}:=\overline{\mbox{Im}(\Phi, F)}\subseteq \cM_{g(B),s}\times \mm_g$ and consider the corresponding projections

\[
\begin{tikzcd}[column sep=small]
& \mathcal{W} \arrow[dl, "p_1"'] \arrow[dr, "p_2"] & \\
\mathcal{M}_{g(B),s} & & \overline{\mathcal{M}}_g
\end{tikzcd}
\]
By the Arakelov-Parshin rigidity \cite{Ar}, \cite{Vi}, if $t:=q(z)$, there are only finitely many families of smooth curves over $B_t\setminus \{\sigma_1(t), \ldots, \sigma_s(t)\bigr\}$, therefore $p_1$ has fibre dimension at most equal to $1$. We have therefore 
$$3g-3\leq \mbox{dim}(\mathcal{W})\leq \mbox{dim}(\cM_{g(B),s})+1=3g(B)-2+s.$$ We thus obtain the inequality $3g-3\leq 3g(B)-2+s$, from which the conclusion follows.
\end{proof}

\subsection{Effective divisors on $\mm_g$}

We recall that for $g\geq 3$, the Picard group $\mbox{Pic}(\mm_g)_{\mathbb Q}$ is freely generated by the Hodge class $\lambda$ and by the boundary classes $\delta_0, \ldots, \delta_{\lfloor \frac{g}{2}\rfloor}$. We denote, as usual $\delta:=\delta_0+\cdots +\delta_{\lfloor \frac{g}{2}\rfloor}$ the total boundary. We retain the map $f\colon B\rightarrow \mm_g$ as above and denote the intersection numbers 
$$\lambda_B:=\mbox{deg}_B f^*(\lambda), \ \  \delta_{i:B}:=\mbox{deg}_Bf^*(\delta_i), \mbox{ for } \ i=0, \ldots, \bigl\lfloor \frac{g}{2}\bigr\rfloor.$$
Note that with the notation of Proposition \ref{prop:st_red}, if $n=\mbox{deg}(h)$, we also have 
$$\lambda_B=\frac{1}{n}\lambda_{B'}=\frac{1}{n}\mbox{deg}_{B'}\bigl(\pi_*\omega_{\pi}\bigr) \ \mbox{ and } \ \ \delta_{i:B}=\frac{1}{n}\delta_{i:B'}=\frac{1}{n}\mbox{deg}_{B'}\bigl(m_{\pi}^*(\delta_i)\bigr).$$

Assuming $f(B)\nsubseteq \Delta_i$ for some $i$, then $f^*(\delta_i)$ can be viewed as an effective $\mathbb Q$-divisor on the smooth curve $B$ and we write 
$f^*(\delta_i)=\sum_{b\in B} \delta_{i,b}(f)\cdot b$.

\vskip 4pt

We recall the definition of the Brill-Noether divisors $\mm_{g,r}^d$ following \cite{HM}, \cite{EH}. If $g$ is chosen such that  $g+1$ is composite, for $r,d>0$ such that 
$g-(r+1)(g-d+r)=-1$, we introduce the locus 
$$\cM_{g,d}^r=\bigl\{[C]\in \cM_g: W^r_d(C)\neq \emptyset \bigr\}.$$
Then $\cM_{g,d}^r$ is an irreducible divisor in $\cM_g$, see \cite{EH2}, and the class of its closure equals 
\begin{equation}\label{eq:bn}
[\mm_{g,d}^r]=c_{g,d,r}\Bigl(\bigl(6+\frac{12}{g+1}\bigr)\lambda-\delta_0-\sum_{i\geq 1} \frac{6i(g-i)}{g+1}\delta_i\Bigr),
\end{equation}
for a positive constant $c_{g,d,r}$ whose exact value is irrelevant for our consideration. If $g$ is such that $g+1$ is prime, then necessarily $g=2k$ is even and we consider the Gieseker-Petri divisor $GP_{2k,k+1}^1$ defined as the branch locus of the generically finite map $\overline{\mathcal{H}}_{2k,k+1}\rightarrow \mm_{2k}$ from the Hurwitz space of degree $k+1$ covers of $\PP^1$. Using \cite[Theorem 2]{EH}, see also \cite[Corollary 1.7]{F2} for a different proof, we have the following formula for the class of its closure 
\begin{equation}\label{eq:gp}
\bigl[\overline{GP}_{2k,k+1}^1\bigr]=c_k\Bigl((6k^2+13k+1)\lambda-k(k+1)\delta_0-(2k-1)(3k+1)\delta_1-\sum_{i=2}^k b_i\delta_i\Bigr),
\end{equation}
where $b_i\geq b_{i-1}$, for $i=2, \ldots, k$. Putting together (\ref{eq:bn}) and (\ref{eq:gp}), we obtain the following:

\begin{proposition}\label{prop:divg}
For $g\geq 140$, there exists an effective $\mathbb Q$-divisor 
$\cD_g$ on $\cM_g$ such that 
$$[\overline{\cD}_g]=a_g\lambda-\delta_0-\sum_{i=1}^{\lfloor \frac{g}{2}\rfloor} c_i \delta_i,$$
where $a_g\leq \frac{61}{10}$, \  and \    $c_i\geq \frac{59}{10}$   \   \ for $i=1, \ldots,  \bigl\lfloor \frac{g}{2}\bigr\rfloor$.
\end{proposition}

We recall \cite{HM} that the canonical class of the stack $\rem_g$  equals 
$K_{\rem_g}=13\lambda-2\delta$. 

\begin{proposition}\label{prop:intnumb2}
Suppose $f\colon B\rightarrow \mm_g$ is as above. Then the following inequality holds:
$$13\lambda_B-2\delta_B\geq \frac{19}{100}\lambda_B+\frac{1}{10}\delta_B+\frac{1029}{100}\delta_{1:B}.$$
\end{proposition}
\begin{proof}
From Proposition \ref{prop:divg}, we can write the following identity 
$$K_{\rem_g}=\frac{21}{10}[\overline{\cD}_g]+\Bigl(13-\frac{21}{10}a_g\Bigr)\lambda+\frac{1}{10}\delta+\frac{21}{10}\sum_{i=1}^{\lfloor \frac{g}{2}\rfloor} (c_i-1)\delta_i.$$ 
We may assume $\mbox{Im}(f)\nsubseteq \overline{\cD}_g$, therefore $\mbox{deg}_B\bigl([\overline{\cD}_g]\bigr)\geq 0$. Since also $13-\frac{21}{10}a_g>\frac{19}{100}$ and $\lambda_B>0$,  the conclusion follows.
\end{proof} 

\subsection{Curves through a general point of $\mm_g$ and the characteristic linear system}

In analogy with the classical theory of \emph{characteristic systems} \cite{Ca}, we would like to use the fact that since we start with a map  $f\colon B\rightarrow \mm_g$ passing through a general point of $\mm_g$, the normal bundle of the map $f$ is generically globally generated, hence it has non-negative degree. 

\vskip 4pt

As in Proposition \ref{prop:arakelov2}, we choose a  family of smooth curves $q\colon \mathcal{B}\rightarrow T$, a dominant morphism $F\colon \mathcal{B}\rightarrow \mm_g$ and a point $t_0\in T$, such that $q^{-1}(t_0)=B$ and $F_{|B}=f$.  We consider the normal sheaf $N_f:=\mbox{Coker}\bigl\{df\colon T_B\rightarrow f^*T_{\mm_g}\bigr\}$ associated to $f$. Since $F$ is dominant, by Sard's Theorem, $dF$ is generically surjective, therefore the induced characteristic map 
$$\chi_f\colon \OO_B^{\oplus \mathrm{dim}(T)}\longrightarrow N_f$$
is generically surjective and accordingly $\mbox{deg}_B(N_f)\geq 0$. At points $b\in \Sigma_{\mathrm{in}}(f)$ of non-trivial inertia, the tangent bundle to the coarse moduli space $\mm_g$ does not coincide however with the one given by Kodaira-Spencer theory, therefore $\mbox{deg}_B(N_f)$ does not necessarily have a modular meaning. In order to overcome this problem, we need an extension of the characteristic system in a mildly stacky setting.   

\vskip 4pt

Keeping the set-up of  Proposition \ref{prop:st_red}, we introduce the restricted tangent bundle 
\begin{equation}\label{eq:E}
E:=T_{\rem_g|B'}=\mathcal{E}xt_{\pi}^1(\Omega_{\pi}, \OO_{X'})
\end{equation}
of the map $B'\rightarrow \rem_g$ into the moduli stack induced by the family $\pi \colon X'\rightarrow B'$. Over each point $y\in B'$ we have the canonical identification of the fibre
$$E_{y}\cong \mathrm{Ext}^1\bigl(\Omega_{\pi^{-1}(y)}, \OO_{\pi^{-1}(y)}\bigr)$$
provided by Kodaira-Spencer theory. Since $\pi$ is a $G$-equivariant family of curves, also $E$ is a $G$-equivariant vector bundle.

We consider the normal sheaf of the map $B'\rightarrow \rem_g$, defined by the exact sequence
$$0\longrightarrow T_{B'}\longrightarrow E\longrightarrow N\longrightarrow 0.$$ 
By pushing forward and taking invariants, we obtain via (\ref{eq:parabolic}) the following exact sequence on sheaves on $B$
\begin{equation}\label{eq:push_inv}
0\longrightarrow T_B(-R)\longrightarrow \bigl(h_*E)^{G}\longrightarrow \bigl(h_*N\bigr)^G\longrightarrow 0.
\end{equation}

\begin{lemma}
The sheaf $(h_*N)^G$ is generically globally generated. In particular, 
$$\mathrm{deg}_B\bigl((h_*N)^G\bigr)\geq 0.$$
\end{lemma}
\begin{proof} 
We retain the notation of Proposition \ref{prop:arakelov2}, in particular we have a family of smooth curves $q\colon \cB\rightarrow T$, a dominant map $F\colon \cB\rightarrow \mm_g$ and the isomorphism $B\cong q^{-1}(t_0)$.  We denote by $\mathfrak{B}$ the normalization of the fibre product $\cB\times_{\mm_g} \rem_g$. Thus $\mathfrak{B}$ is a Deligne-Mumford stack having $\mathcal{B}$ as its coarse moduli space and we have a representable morphism $\widetilde{F}\colon \mathfrak{B}\rightarrow \rem_g$. Setting $\mathfrak{B}_{t_0}:=B\times_{\mm_g} \rem_g$, we denote by $\tilde{f}\colon \mathfrak{B}_{t_0}\rightarrow \rem_g$ the induced morphism.

We write down the relative tangent sequence and the Kodaira-Spencer map, to obtain the following commutative diagram:
\begin{equation}\label{eq:diagram1}
\begin{array}{ccccccccc}
0&\longrightarrow&T_{\mathfrak{B}_{t_0}}&\longrightarrow&T_{\mathfrak B|\mathfrak{B}_{t_0}}
&\longrightarrow&T_{t_0}(T) \otimes\mathcal O_{\mathfrak{B}_{t_0}}&\longrightarrow&0\\
&&\Vert&&\downarrow&&\downarrow&&\\
0&\longrightarrow&T_{\mathfrak{B}_{t_0}}&\longrightarrow& \tilde{f}^*T_{\rem_g}
&\longrightarrow&N_{\tilde{f}}&\longrightarrow&0.
\end{array}
\end{equation}

Since the morphism $\widetilde{F}\colon \mathfrak{B}\rightarrow \rem_g$ is dominant its differential $d\widetilde{F}\colon T_{\mathfrak{B}}\rightarrow \widetilde{F}^* T_{\rem_g}$ is generically surjective. 
Consequently, the characteristic map
\[
T_{t_0}(T) \otimes\mathcal O_{\mathfrak{B}_{t_0}}\longrightarrow N_{\tilde{f}}
\]
is generically surjective, therefore the normal sheaf $N_{\tilde{f}}$ is generically globally generated.

\vskip 4pt

The map $B'\rightarrow \rem_g$ factors through  $\mathfrak{B}_{t_0}$ and we denote by 
$$r\colon B'\longrightarrow \mathfrak{B}_{t_0} \ \ \mbox{ and } \ \  p\colon \mathfrak{B}_{t_0}\longrightarrow B$$
the induced morphisms such that $h=p\circ r$. Apply the functor $p_*$ to the lower row of the commutative diagram (\ref{eq:diagram1}) and, using that $p_*(T_{\mathfrak{B}_{t_0}})=T_B(-\Sigma_{\mathrm{in}}(f))$, we obtain the following exact sequence on $B$:
$$0\longrightarrow T_B\bigl(-\Sigma_{\mathrm{in}}(f)\bigr)\longrightarrow (h_*E)^G\longrightarrow p_*(N_{\tilde{f}})\longrightarrow 0.$$
To show that also $(h_*N)^G$ is generically globally generated, we use the following exact sequence, bringing the argument to an end
$$0\longrightarrow \frac{T_B(-\Sigma_{\mathrm{in}}(f))}{T_B(-R)}\longrightarrow (h_*N)^G\longrightarrow p_*(N_{\tilde{f}})\longrightarrow 0.$$

\end{proof}

The next result is essential in the proof of Theorem \ref{thm:main}, for it provides a lower bound on the genus $g(B)$ of the base of a map $f$ belonging to a covering family for $\mm_g$:

\begin{proposition}\label{eq:ineq3} 
Suppose $f\colon B\rightarrow \mm_g$ is as above. The following inequality holds:
$$2g(B)-2 \geq 13\lambda_B-2\delta_B+\sum_{b\in \Sigma_{\mathrm{in}}(f)} \bigl(\mathrm{age}_b(E)-1\bigr).$$
\end{proposition}
\begin{proof}
We have the following exact sequence on $B$
$$0\longrightarrow T_B(-\Sigma_{\mathrm{in}}(f))\longrightarrow (h_*E)^G\longrightarrow p_*(N_{\tilde{f}})\longrightarrow 0.$$
Since $p_*(N_{\tilde{f}})$ is generically globally generated, it follows that $\mbox{deg}_B \ p_*(N_{\tilde{f}})\geq 0$, therefore 
$\mbox{deg } (h_*E)^G \geq \mbox{deg } T_B(-\Sigma_{\mathrm{in}}(f))=2-2g(B)-\bigl|\Sigma_{\mathrm{in}}(f)\bigr|$. Applying (\ref{eq:parabolic}), we obtain 
$$\mbox{deg }(h_*E)^G=-K_{\rem_g|B}-\sum_{b\in \Sigma_{\mathrm{in}}(f)} \mathrm{age}_b(E),$$
therefore, using \cite[Theorem 2]{HM}, we can write down the following inequality
$$2\delta_B-13\lambda_B-\sum_{b\in B} \mathrm{age}_b(E)\geq 2-2g(B)-\bigl|\Sigma_{\mathrm{in}}(f)\bigr|,$$
from which the conclusion follows. 

\end{proof}

\section{Age analysis for automorphisms of stable curves}

In order to prove Theorem \ref{thm:main}, we need to take advantage of Proposition \ref{eq:ineq3}. That requires lower bounds on the ages of the vector bundle $E$ at all points. We begin with some preparation.

\begin{proposition}\label{prop:smooth_age}
Let $C$ be a smooth curve of genus $g\geq 2$ and $\tau\in \mathrm{Aut}(C)$ be a non-trivial automorphism. Then 
$$\mathrm{age}_{H^1(C,T_C)}(\tau)\geq \frac{g-2}{2}.$$
\end{proposition}
\begin{proof}
Set $m:=\mbox{ord}(\tau)\geq 2$ and $\zeta=\exp\bigl(\frac{2\pi i}{m}\bigr)$. The automorphism $\tau$ acts on the space $H^0(C,\omega_C^2)$ of quadratic differentials and by Serre duality 
it suffices to prove that $\mathrm{age}_{H^0(C,\omega_C^2)}(\tau)\geq \frac{g-2}{2}$. 

\vskip 3pt

To that end, we fix an $r$-dimensional eigenspace $V\subseteq H^0(C,\omega_C^2)$ corresponding to $\tau$. We choose general points $p_1, \ldots, p_{r-1}\in C$ lying in different free orbits of $\tau$. For dimension reasons, there exists a quadratic differential $0\neq q\in V$ vanishing at $p_1, \ldots, p_{r-1}$. Since $\tau^*(q)=\zeta^k\cdot q$, for some $k\in \mathbb Z_{>0}$, the form $q$ also vanishes at the points in the $\tau$-orbits of $p_1, \ldots, p_{r-1}$. In particular,
$$\mbox{div}(q)\geq \Bigl(p_1+\tau(p_1)+\cdots+\tau^{m-1}(p_1)\Bigr)+\cdots+ \Bigl(p_{r-1}+\tau(p_{r-1})+\cdots+\tau^{m-1}(p_{r-1})\Bigr).$$
The right hand side consists of $m(r-1)$ distinct points, hence $\mbox{deg}(\omega_C^2)\geq m(r-1)$, thus
\begin{equation}\label{eq:ineq4}
r=\mbox{dim}(V)\leq 1+\frac{4(g-1)}{m}.
\end{equation}  
Let us write now $H^0(C,\omega_C^2)=\bigoplus_{j=0}^{m-1} V_j$, where $V_j$ is the eigenspace corresponding to the eigenvalue $\zeta^j$ and we set $n_j:=\mbox{dim}(V_j)$, for $j=0, \ldots, m-1$.
Then $$\mathrm{age}(\tau)=\frac{1}{m}\sum_{j=0}^{m-1} jn_j.$$
Setting $N:=3g-3$ and $M:=1+\frac{4(g-1)}{m}$, using (\ref{eq:ineq4}), we have the following inequalities 
\begin{align*}
N^2=\sum_{j=0}^{m-1} n_j^2+2\sum_{i<j} n_in_j\leq  M \sum_{j=0}^{m-1} n_j+ 2\sum_{j=0}^{m-1} n_j \left(\sum_{i=0}^{j-1} n_i\right)
\leq M\cdot N+2M\sum_{j=0}^{m-1} jn_j,
\end{align*}
thus 
\begin{equation}\label{eq:age_estimate}
\mathrm{age}(\tau)\geq \frac{9(g-1)^2}{2(m+4g-4)}-\frac{3(g-1)}{2m}.
\end{equation}
To finish the proof, it is enough to invoke Wiman's inequality $m\leq 4g+2$, on the order of the automorphism on a curve, see e.g. \cite[Theorem 7.5]{FaM} for a modern presentation. This takes care of the case $m\geq 3$. In the case $m=2$, when $\tau$ is an involution of $C$, we denote by $\overline{C}:=C/\langle \tau\rangle$ the quotient curve. Then $H^1(C,T_C)^{(-1)}=g+g(\overline{D})-2$, hence $\mathrm{age}(\tau)=\frac{g+g(\overline{C})-2}{2}\geq \frac{g-2}{2}$. This finishes the proof.
\end{proof}

We now move to age estimates for automorphisms of stable curves acting on the tangent space to the moduli stack $\rem_g$. Let $C$ be a stable curve of genus $g$ and denote by $\Gamma(C)=\bigl(V(C),E(C)\bigr)$ its dual graph. We have the following well-known exact sequence, see \cite[p.33]{HM}
\begin{equation}\label{eq:deformations}
0\longrightarrow \bigoplus_{v\in V(C)} H^1\bigl(C_v, T_{C_v}(-D_v)\bigr)\longrightarrow \mbox{Ext}^1(\Omega_C, \OO_C)\longrightarrow \bigoplus_{q\in E(C)} T_{q_+}(\widetilde{C})\otimes T_{q_-}(\widetilde{C})\rightarrow 0,
\end{equation} 
where $\nu\colon \widetilde{C}\rightarrow C$ is the normalization map,  $C_v$ is the irreducible component of $\widetilde{C}$ corresponding to the vertex $v\in V(C)$,  $\nu^{-1}(q)=\{q_+, q_-\}$,  and $D_v$ is the effective divisor on $C_v$ consisting of those points that lie over $C_{\mathrm{sing}}$. Note also the canonical identification 
\begin{equation}\label{eq:deformations2}
T_q^1=\mbox{Ext}^1_{\OO_{C,q}}\bigl(\Omega_{\OO_{C,q}}^1, \OO_{C,q}\bigr)\cong T_{q_+}(\widetilde{C})\otimes T_{q_-}(\widetilde{C}).
\end{equation}
If $\Delta_q$ denotes the boundary divisor of the versal deformation space $\bigl(\mbox{Def}(C), 0\bigr)$ of $C$ which preserve the node $q$, then we have the canonical identification $$T_q^1\cong N_{{\Delta_q/\mathrm{Def}(C)},0}.$$ 
We refer to \cite[p.144-148]{HMo2} for a lengthy discussion on the interplay of divisor class calculation on the moduli stack $\rem_g$ and the coarse moduli space $\mm_g$ respectively. 

\vskip 4pt

We have an injective  homomorphism $\mbox{Aut}(C)\hookrightarrow \mbox{Aut}(\widetilde{C})$, but an automorphism of $C$ may permute the components of $\widetilde{C}$. If $\sigma\in \mbox{Aut}(C)$ preserves each irreducible component $C_v$, then via the sequence (\ref{eq:deformations}) we can compute the age of $\sigma$ by restriction to each irreducible component. In the case $\sigma$ permutes a cycle of components of $C$ we have a uniform estimate of the age. The question being of linear algebra nature,  we state it as such:

\begin{proposition}\label{prop:cycle}
We consider a complex vector space $W=V_1\oplus\cdots\oplus V_r$, where $\mathrm{dim}(V_i)=v$  for $i=1, \ldots, r$. Let $\sigma\in \mathrm{Aut}(W)$ be an automorphism  which cyclically permutes the summands of $W$. Set $\tau:=\sigma^r_{|V_1}\in \mathrm{Aut}(V_1)$. Then
\[
\mathrm{age}_W(\sigma)=\frac{v(r-1)}{2}+\mathrm{age}_{V_1}(\tau)\geq \frac{v(r-1)}{2}.
\]
\end{proposition}
\begin{proof}
Let $w\in V_1$ be an eigenvector of $\tau$, with $\tau(w)=\mathrm{exp}(2\pi i \alpha)\cdot w$, where $0\leq \alpha<1$. Set $U:=\langle w, \sigma(w), \ldots, \sigma^{r-1}(w)\rangle$. Note that $\mbox{dim}(U)=r$, because the vectors $\sigma^i(w)$ belong to different summands of $W$. The characteristic polynomial of 
the restriction $\sigma_{|U}$ equals $X^r-\exp(2\pi i\alpha)$, thus the corresponding eigenvalues are $\mathrm{exp} \bigl(2\pi i\frac{\alpha+k}{r}\bigr)$, where $k=0, \ldots, r-1$. The corresponding age contribution equals therefore
$$\mathrm{age}_U(\sigma)=\sum_{k=0}^{r-1}\frac{\alpha+k}{r}=\alpha+\frac{r-1}{2}.$$
Repeating this procedure with every eigenvector of $\tau$, we finally obtain the formula 
$$\mathrm{age}_{V}(\sigma)=\mathrm{age}_{V_1}(\tau)+\frac{v(r-1)}{2}.$$
\end{proof}

\begin{proposition}\label{eq:cycle2}
Let $C$ be a stable curve of genus $g$ and $\sigma\in \mathrm{Aut}(C)$ such that 
$$\mathrm{age}_{\mathrm{Ext}^1(\Omega_C, \OO_C)}(\sigma)< 2.$$
We consider a $\sigma$-orbit of length $r$ of the components of the normalization $\widetilde{C}$ of $C$ and let $Y$ a representative of this orbit and $\tau=\sigma^r_{|Y}\in \mathrm{Aut}(Y)$. Then:
\begin{enumerate}
\item If $g(Y)\geq 2$, then $\sigma(Y)=Y$. In this case, if $\sigma_{Y}\neq \mathrm{id}_Y$, then $g(Y)\leq 5$ and moreover $\mathrm{ord}(\sigma_{Y})\leq 22$.
\item If $Y$ is elliptic, then $\mathrm{ord}(\tau)\leq 6$.
\item If $Y$ is rational, then $\mathrm{ord}(\tau)\leq 6$. 
\end{enumerate}
\end{proposition}
\begin{proof}
We use throughout the exact sequence (\ref{eq:deformations}) and note that the age is additive on components. We fix a $\sigma$-orbit $Y_1, \ldots, Y_r$ of length $r$  then let $D_i\subset Y_i$ be the effective divisor consisting of those points on $Y_i$ which lie over nodes of $C$. Set $(Y,D):=(Y_1,D_1)$. The subspace 
$$U:=\bigoplus_{i=1}^r H^1\bigl(Y_i,T_{Y_i}(-D_i)\bigr)\subseteq \mbox{Ext}^1(\Omega_C, \OO_C)$$ is
$\sigma$-invariant. By applying Proposition \ref{prop:cycle}, the age contribution of this orbit equals 
$$\frac{r-1}{2}h^1(T_Y(-D))+\mathrm{age}_{H^1(T_Y(-D))}(\tau)\leq \mathrm{age}_{\mathrm{Ext}^1(\omega_Y, \OO_Y)}(\sigma)<2 $$
If $g(Y)\geq 2$, then $h^1\bigl(Y, T_Y(-D)\bigr)\geq 3g(Y)-3+\mathrm{deg}(D)\geq 4$, since $D$ cannot be empty. 
Then $2\geq 2(r-1)$, forcing $r=1$, or equivalently, $\sigma$ fixes the component $Y$.  

\vskip 4pt

Assume now that $\sigma_{|Y}\neq \mbox{id}_Y$. Using the surjection $H^1(Y, T_Y(-D))\twoheadrightarrow H^1(Y,T_Y)$, we obtain via Proposition \ref{prop:smooth_age} the following estimates
$$\frac{g(Y)-2}{2}\leq \mathrm{age}_{H^1(T_Y)}(\sigma)\leq \mathrm{age}_{H^1(T_Y(-D))}(\sigma)<2,$$
which yields $g(Y)\leq 5$. Applying again Wiman's bound, $\mbox{ord}(\tau)\leq 4g(Y)+2\leq 22$.

\vskip 4pt

Assume now $Y$ is an elliptic curve. There are two possibilities for $\tau\in \mbox{Aut}(Y)$. If $\tau$ has a fixed point, then without any assumption on $\mathrm{age}(\sigma)$, we obtain $\mbox{ord}(\tau)\leq 6$. If $\tau$ has no fixed point, then $\tau$ is a translation by a torsion point of order $m$.  In particular,  $\tau$ acts trivially on both $H^0(Y,T_Y)$ and $H^1(Y,T_Y)$. From the exact sequence
\begin{equation}\label{eq:ex_seqY}
0\longrightarrow H^0(Y,T_Y)\longrightarrow \bigoplus_{p\in D} T_p(Y)\longrightarrow H^1(Y, T_Y(-D))\longrightarrow H^1(Y,T_Y)\longrightarrow 0,
\end{equation}
we obtain therefore
$$\mathrm{age}_{H^1(T_Y(-D))}(\tau)=\mathrm{age}_{\bigoplus_{p\in D} T_p(Y)}(\tau).$$
Since $D\neq \emptyset$ is $\tau$-invariant, it must contain at least one orbit $p, \tau(p), \ldots, \tau^{m-1}(p)$. Applying now Proposition \ref{prop:cycle} to the vector space $U:=\bigoplus_{p\in D} T_p(Y)$, we obtain the inequality 
$$2>\mathrm{age}_{H^1(T_Y(-D))}(\tau)\geq \mathrm{age}_{U}(\tau)\geq \frac{m-1}{2},$$
hence $m=\mbox{ord}(\tau)\leq 4$. Therefore, in both cases when $Y$ is elliptic, we obtain $\mbox{ord}(\tau)\leq 6$.

\vskip 4pt

The last case we consider is when $Y\cong \PP^1$. Since $\tau$ is an automorphism of $Y$ of order $m$, it is of the form $z\mapsto \zeta\cdot z$, 
where $\zeta$ is a primitive $m$-th root of unity. Then the eigenvalues of $\tau^*\colon H^0(Y, T_Y)\rightarrow H^0(Y,T_Y)$ are $\zeta, \zeta^{-1}$ and $1$ and we compute directly that $\mathrm{age}_{H^0(T_Y)}(\tau)=1$. Note that $\tau$ has two fixed points. By stability, $\mbox{deg}(D)\geq 3$, hence the $\tau$-invariant divisor $D$ must contain a length $m$ orbit of $\tau$. We write down the exact sequence (\ref{eq:ex_seqY}), where this time $H^1(Y, T_Y)\cong 0$. From Proposition \ref{prop:cycle}, we obtain $\mathrm{age}_U(\tau)\geq \frac{m-1}{2}$, hence 
$$2 > \mathrm{age}_{H^1(T_Y(-D))}(\tau)=\mathrm{age}_{U}(\tau)-\mathrm{age}_{H^0(T_Y)}(\tau)\geq \frac{m-1}{2}-1=\frac{m-3}{2},$$
thus obtaining $m\leq 6$, which finishes the proof.
\end{proof}

We now return to the set-up of Proposition \ref{eq:ineq3} and recall the definition (\ref{eq:E}) of the vector bundle $E$ on the curve $C=\pi^{-1}(y)$, where $y\in h^{-1}(b)$. We show that a low age at any point corresponding to a singular fibre of $\pi$, corresponds to a high boundary contribution.

\begin{proposition}\label{prop:bdry}
Let $f\colon B\rightarrow \mm_g$ be  a map as above, with $g\geq 140$. For  $b\in \Sigma_{\mathrm{sing}}(f)$, we set $\delta_b(f):=\mathrm{mult}_b f^*(\delta)$. For any such $b$, if $\mathrm{age}_b(E)<2$, then $\delta_b(f) \geq \frac{1}{22}$.
\end{proposition}
\begin{proof}
We recall (\ref{eq:induced}) the representation $\rho_y\colon G_y\rightarrow \mbox{Aut}(C)$ and that $\sigma_y=\rho_y(\gamma_y)$. We choose a node $q$ of $C$ and we denote by $q_-$ and $q_+$ the points on the normalization $\widetilde{C}$ lying over $C$. Set $\ell:=\mbox{min}\bigl\{j>0: \sigma_y^j(q)=q\bigr\}$, in particular $\ell$ divides $e_b=|G_y|$. As explained, $\sigma_y$ induces an automorphism of $\widetilde{C}$ and there are two possibilities.

\vskip 4pt

First, we assume $\sigma_y^{\ell}$ fixes both points $q_-$ and $q_+$. The action of $\mbox{Aut}(C)$ on the sequence (\ref{eq:deformations}) gives rise to an action of $\sigma_y^{\ell}$ on $T_q^1$ and thus to a character $$\chi\colon \langle \sigma_{y}^{\ell}\rangle \longrightarrow GL(T^1_q)\cong \mathbb C^*.$$
 We claim that $\mbox{ord}(\chi)\leq 484$. Indeed, we denote by $Y_+$ and $Y_-$ the components of $\widetilde{C}$ containing the points $q_{+}$ and $q_-$ respectively. Then $\sigma_y^{\ell}$ fixes both $Y_+$ and $Y_-$ and from 
Proposition \ref{eq:cycle2}, we obtain the estimates  $\mbox{ord}(\sigma^{\ell}_{y|Y_+})\leq 22$ and $\mbox{ord}(\sigma^{\ell}_{y|Y_-})\leq 22$, thus $\mbox{ord}(\chi)\leq 22\cdot22=484$. 

\vskip 4pt

The second possibility is that $\sigma_y^{\ell}$ swaps the points $q_+$ and $q_-$. In this case, observe that $\sigma_y^{2\ell}$ preserves both $q_+$ and $q_-$. Furthermore, since $T_{q_+}(\widetilde{C}) \otimes T_{q_-}(\widetilde{C})$ is $1$-dimensional, it follows that $\chi(\sigma_y^{\ell})$ is the eigenvalue of $\sigma_y^{2\ell}$ on $T_{q_+}(\widetilde{C})$. From Proposition \ref{eq:cycle2}, we get the bound $\mbox{ord}(\chi)\leq 22$.    

\vskip 4pt

To estimate the contribution to $\delta_b(f)$ coming from the node $q\in C_{\mathrm{sing}}$, let us assume that there are local coordinates $u$ around $y$ on $B'$ respectively $(z,w)$ around $q$ on $X'$ such that the local equation of the family $\pi$ around the point $q$ equals 
$zw=u^{k_q}$, for $k_q\in \mathbb Z_{>0}$. This induces a canonical identification, see also \cite[p. 147]{HMo2} 
\begin{equation}\label{eq:ident1}
T_q^1=T_{q_+}(\widetilde{C})\otimes T_{q_-}(\widetilde{C})\cong \bigl(T_{y}(B')\bigr)^{\otimes k_q}.
\end{equation}
Since, by definition, $\gamma_y$  acts on $T_y(B')$ by multiplication by $\mathrm{exp}\bigl(\frac{2\pi i}{e_b}\bigr)$, hence $\gamma_y^{\ell}$ acts on $\bigl(T_y(B')\bigr)^{\otimes k_q}$ by multiplication by $\mbox{exp}\bigl(\frac{2\pi i \ell k_q}{e_b}\bigr)$. Thus $\mbox{ord}(\chi)=\frac{e_b}{\mathrm{gcd}(e_b,\ell k_q)}\leq 484$.

\vskip 3pt
On the other hand we have the following relation,  
$$\delta_b(f)=\frac{1}{e_b}\delta_y\bigl(m_{\pi}\bigr)=\frac{1}{e_b}\mathrm{mult}_y\bigl(m_{\pi}^*(\delta)\bigr).$$ 
The contribution of $q$  to $\mathrm{mult}_y\bigl(m_{\pi}^*(\delta)\bigr)$ is equal to $k_q$. The family $\pi\colon X'\rightarrow B'$ being $G$-equivariant, each of the $\ell$ nodes $q, \sigma_y(q), \ldots, \sigma_y^{\ell-1}(q)$ contributes with the same quantity $k_q$ to $\mathrm{mult}_y\bigl(m_{\pi}^*(\delta)\bigr)$, therefore we find the following estimate
\begin{equation}\label{eq:nodal_est}
\delta_b(f)=\frac{1}{e_b}\mathrm{mult}_y\bigl(m_{\pi}^*(\delta)\bigr)\geq \frac{\ell k_q}{e_b}\geq \frac{1}{484}.
\end{equation}

If $\widetilde{C}$ has a component of genus at least $6$, there exists a node $q\in C_{\mathrm{sing}}$ such that one of the points $q_+$ and $q_-$, say $q_+$, lies on a component $Y$ of $\widetilde{C}$ of genus at least $6$. By Proposition \ref{eq:cycle2}, we get that $\tau=\mathrm{id_Y}$. If $Y_-$ denotes the component of $\widetilde{C}$ containing $q_-$, it follows that the action of $\sigma_y$ on $T_q^1$ coincides with its action on $T_{q-}(Y_-)$, therefore $\mbox{ord}(\chi)\leq 22$, by Proposition \ref{eq:cycle2}. In particular,  $\delta_b(f)\geq \frac{1}{22}$. If every component of $\widetilde{C}$ has genus at most $5$, then $C$ has at least $\frac{g}{5}-1\geq 27$ nodes. This is the point, where we use that $g\geq 140$

\vskip 3pt
Assume $C$ has $e$ nodes breaking into $\OO_1, \ldots, \OO_c$ orbits under the action of $\sigma_y$. Setting $\ell_i:=|\OO_i|$, by applying Proposition \ref{prop:cycle} we obtain 
$$\mathrm{age}_{\oplus_{q\in \OO_i} T_q^1}(\sigma_y)\geq \frac{\ell_i-1}{2}, \ \ \mbox{ for } \ i=1, \ldots, c.$$
It follows that we can write 
$$2>\mathrm{age}(\sigma_y)\geq \sum_{i=1}^c \frac{\ell_i-1}{2}=\frac{e-c}{2},$$
therefore $c\geq |C_{\mathrm{sing}}|-3\geq 24$.  Via (\ref{eq:nodal_est}), each orbit $\OO_i$ gives a contribution $\geq \frac{1}{484}$ to $\delta_b(f)$, hence we conclude $\delta_b(f)\geq \frac{24}{484}>\frac{1}{22}$, which finishes the proof.
\end{proof}

\begin{proposition}\label{prop:local1}
Set $g\geq 4$ and keep $f\colon B\rightarrow \mm_g$ as above. Assume $b\in \Sigma_{\mathrm{in}}(f)$ is a point  such that $\mathrm{age}_b(E)<1$. Then $\delta_{1,b}(f)\geq \frac{1}{6}$.
\end{proposition}
\begin{proof}
We retain the notation of Proposition \ref{prop:bdry}. We fix $y\in h^{-1}(b)$ and set $C=\pi^{-1}(y)$ such that $\mathrm{age}_{\mathrm{Ext}^1(\Omega_C, \OO_C)}(\sigma_y)<1$. Since $b\in \Sigma_{\mathrm{in}}(f)$, clearly $\sigma_y\in \mbox{Aut}(C)$ is non-trivial. We apply \cite[Theorem 2]{HM}. Since $\mathrm{age}(\sigma_y)<1$, it follows that $C=C_1\cup E$, where $C_1$ is a stable curve of genus $g-1$ and $E$ is stable curve of arithmetic genus $1$, such that $C_1\cap E=\{q\}$ and $\sigma_{y|C_1}=\mathrm{id}_{C_1}$ and $\mbox{ord}(\sigma_{y|E})\in \{2,4,6\}$. In particular, the orbit length of $q$ under the action of $\langle \sigma_y\rangle$ is equal to $1$. We use once more the identification (\ref{eq:ident1}) and we can write 
$$\delta_{1,b}(f)=\frac{1}{e_b}\mathrm{mult}_y\bigl(m_{\pi}^*(\delta_1)\bigr)\geq \frac{k_q}{e_b}\geq \frac{1}{\mathrm{ord}(\sigma_{y|E})}\geq \frac{1}{6},$$
which finishes the proof.
\end{proof}

We mention a final estimate, useful for establishing Theorem \ref{thm:ascov}. The proof uses the same ideas as those in the proofs of Propositions \ref{prop:smooth_age}, \ref{prop:bdry} and \ref{prop:local1} and we skip it:

\begin{proposition}\label{prop:est5}
We fix $n\geq 2$ and $g\geq (2n+1)(10n+6)$ and $f\colon B\rightarrow \mm_g$ as above. If $b\in \Sigma(f)$ is such that $\mathrm{age}_b(E)<n$, then $b\in \Sigma_{\mathrm{sing}}(f)$ and $\delta_b(f)\geq \frac{1}{8n+6}$.
\end{proposition}

\vskip 4pt

We are finally in a position to establish the lower bound on $g(B)$ in terms of age contributions:

\begin{theorem}\label{thm:est4}
Assume $g\geq 140$ and let $f\colon B\longrightarrow \mm_g$ be a general member of a covering family. Then 
$$2g(B)-2\geq \frac{19}{100}\lambda_B+\frac{1}{220}\bigl|\Sigma(f)\bigr|.$$
\end{theorem}
\begin{proof}
We combine Propositions \ref{prop:divg} and \ref{eq:ineq3} and we obtain the following inequality
$$2g(B)-2\geq \frac{19}{100}\lambda_B+\frac{1}{10}\delta_B+\frac{1029}{100}\delta_{1:B}+\sum_{b\in \Sigma_{\mathrm{in}}(f)} \bigl(\mathrm{age}_b(E)-1\bigr).$$
We argue that this inequality, coupled with estimates from Proposition \ref{prop:bdry} and \ref{prop:local1} finish the proof.
Assume first $b\in \Sigma_{\mathrm{in}}(f)$ such that $\mathrm{age}_b(E)<1$. Then by Proposition \ref{prop:local1}, we have $\delta_{1,b}(f)\geq \frac{1}{6}$. In particular, since $\delta_{1:B}=\sum_{b\in B} \delta_{1,b}(f)$, we have
$$\frac{1029}{100}\delta_{1,b}(f)+\mathrm{age}_b(E)-1\geq \frac{1029}{600}-1>0.$$ 
It follows, the following inequality holds 
\begin{equation}\label{eq:final_est}
2g(B)-2\geq \frac{19}{100}\lambda_B+\frac{1}{10}\delta_B+\sum_{\substack{b\in \Sigma_{\mathrm{in}}(f)\\ \mathrm{age}_b(E)\geq 1}} \bigl(\mathrm{age}_b(E)-1\bigr).
\end{equation}
We focus on the last sum in (\ref{eq:final_est}). If $b\in B$ is such that $\mathrm{age}_b(E)\geq 2$, then $\mathrm{age}_b(E)-1\geq 1$, that is, the contribution of such $b\in B$ to the sum  is at least $1$. If $\mathrm{age}_b(E)<2$, then by part (i) of Proposition \ref{prop:smooth_age}, we find $b\in \Sigma_{\mathrm{sing}}(f)$, for else $\sigma_y$ would be an automorphism of a smooth curve. Via Proposition \ref{prop:bdry}, we find $\delta_{b}(f)\geq \frac{1}{22}$, that is, $\frac{1}{10}\delta_b(f)\geq \frac{1}{220}$, thus each such point $b\in B$ contributes to (\ref{eq:final_est}) at least with $\frac{1}{220}$, which finishes the proof.  
\end{proof}

\section{Bounding the covering genus in terms of the slope of $\mm_g$.}
We now explain the proof of Theorem \ref{thm:ascov}. We shall concentrate on establishing the first estimate, that is,
$$\mathrm{liminf}_{g\rightarrow \infty} \frac{\mathrm{cov.gen}(\mm_g)}{g}\geq 1,$$
the second one being an easy consequence.

\vskip 5pt

\noindent \emph{Proof of Theorem \ref{thm:ascov}.} We keep the notation from the previous section and fix $n\in \mathbb Z_{\geq 2}$. From the definition of the slope $s(\mm_g)$, we have the inequality $\delta_B\leq s(\mm_g)\lambda_B$. From Proposition \ref{prop:est5}, we have  
$\bigl|\bigl\{b\in \Sigma(f):\mathrm{age}_b(E)<n\bigr\}\bigr|\leq (8n+6)\delta_B$.
It follows that 
\begin{align*}
\bigl|\Sigma(f)\bigr|\leq (8n+6)\delta_B+\frac{1}{n-1} \sum_{\substack{b\in \Sigma_{\mathrm{in}}(f)\\ \mathrm{age}_b(E)\geq 1}} \bigl(\mathrm{age}_b(E)-1\bigr)\leq \\
\mbox{max}\Bigl\{\frac{100(8n+6)}{19}s(\mm_g),\frac{1}{n-1}\Bigr\}\Bigl(\frac{19}{100}\lambda_B+\sum_{\substack{b\in \Sigma_{\mathrm{in}}(f)\\ \mathrm{age}_b(E)\geq 1}} \bigl(\mathrm{age}_b(E)-1\bigr)\Bigr),
\end{align*}
where, via (\ref{eq:final_est}) the second factor in the last inequality does not exceed $2g(B)-2$. From \cite{BG}, we have $\mbox{lim}_{g\rightarrow  \infty} s(\mm_g)=0$, thus there exists $g_0(n)\geq \mathrm{max}\{140,(2n+1)(10n+6)\}$  such that 
$$s(\mm_g)\leq \frac{19}{100(8n+6)(n-1)},$$
for all $g\geq g_0(n)$. In this case we obtain from the above inequality the following estimate
\begin{equation}\label{eq:est7}
\bigl|\Sigma(f)\bigr|\leq \frac{2g(B)-2}{n-1}.
\end{equation} 
Combining this with the inequality provided by Proposition \ref{prop:arakelov2}, we obtain 
$$\frac{\mathrm{cov.gen}(\mm_g)}{g}\geq \frac{1}{g}+\frac{3-\frac{4}{g}}{3+\frac{2}{n-1}}.$$
Keeping $n$ fixed and letting $g\rightarrow \infty$, we obtain 
$$\mathrm{liminf}_{g\rightarrow \infty} \frac{\mathrm{cov.gen}(\mm_g)}{g}\geq \frac{3(n-1)}{3n-1}.$$ The conclusion now follows, by letting $n\rightarrow \infty$. 
\hfill $\Box$

\vskip 6pt



\vskip 9pt

\noindent
\emph{AI usage statement}.
ChatGPT-6 Astra was used for exploratory computations, reference search, and interactive feedback on the manuscript. The paper has been completely written by the author who takes full responsibility for all content.


\begin{thebibliography}{aaaaaaa}
\bibitem[AGV]{AGV} D. Abramovich, T. Graber and A. Vistoli, {\em{Gromov–Witten theory of Deligne–Mumford stacks}}, American Journal of Math. \textbf{130} (2008),  1337--1398.
\bibitem[AVA]{AVA} D. Abramovich and A. V\'arilly-Alvarado, {\em{Level structures on Abelian varieties, Kodaira dimensions, and Lang's conjecture}}, Advances in Mathematics \textbf{329} (2018), 523--540.    
\bibitem[Ar]{Ar} S.  Arakelov, {\em{Families of algebraic curves with fixed degeneracies}}, Mathematics of the USSR-Izvestiya \textbf{5} (1971), 1277--1302.
\bibitem[AC]{AC} E. Arbarello and M. Cornalba, {\em{Footnotes to a paper of Beniamino Segre}}, Math. Annalen \textbf{256} (1981), 341--362.
\bibitem[BG]{BG} B. Bakker and S. Grushevsky, {\em{The asymptotic slopes of $\mm_g$ and $\overline{\cA}_g$}}, arXiv:2612.02343.
\bibitem[BPELU]{BPELU} F. Bastianelli, P. De Poi, L. Ein, R. Lazarsfeld and B. Ullery, {\em{Measures of irrationality for hypersurfaces of large degree}}, Compositio Math. \textbf{153} (2017),  2368--2393.
\bibitem[BV]{BV} A. Bruno and A. Verra, {\em{$\cM_{15}$ is rationally connected}},  in: Projective  varieties  with  unexpected  properties,  51--65,  Walter  de  Gruyter 2005.
\bibitem[Br]{Br} Y. Brunebarbe, {\em{A strong hyperbolicity property of locally symmetric varieties}}, Annales Sci. \'Ecole  Normale Sup\'erieure \textbf{53} (2020),  1545--1560. 
\bibitem[Cad]{Cad} B. Cadorel, {\em{Subvarieties of quotients of bounded symmetric domains}}, Math. Annalen \textbf{384} (2022), 1--38.   
\bibitem[CC]{CC}
A.~Castorena and C.~Ciliberto,
\emph{On a theorem of Castelnuovo and applications
to moduli},
Kyoto Journal of Math. \textbf{51} (2011),
633--645.       
\bibitem[Ca]{Ca} F. Catanese, {\em{Moduli of algebraic surfaces}}, in: Theory of Moduli, Lecture Notes in Mathematics 1337, Springer-Verlag, Berlin, 1988, 1--83.    
\bibitem[CR1]{CR1} M. C. Chang and Z. Ran, {\em{Unirationality of
the moduli space of curves of genus $11$, $13$ (and $12$)}}, Inventiones
Math. \textbf{76} (1984), 41--54.
\bibitem[CR2]{CR2} M. C. Chang and Z. Ran, {\em{The Kodaira dimension of the
moduli space of curves of genus $15$}}, Journal of Differential Geometry \textbf{24} (1986), 205--220.
\bibitem[DM]{DM} P. Deligne and D. Mumford, {\em{The irreducibility of the space of curves of given genus}}, Publications Math. de l'IH\'ES \textbf{36} (1969), 75--109.
\bibitem[EH1]{EH} D. Eisenbud and J. Harris,  {\em{The Kodaira dimension  of the
moduli space of curves of genus $\geq 23$}}, Inventiones Math.
\textbf{90} (1987), 359--387.
\bibitem[EH2]{EH2} D. Eisenbud and J. Harris, {\em{Irreducibility of some families of linear series with Brill-Noether number $-1$}},
Annales Sci. \'Ecole  Normale Sup\'erieure \textbf{22} (1989), 33--53.
\bibitem[FaM]{FaM} B. Farb and D. Margalit, {\em{A Primer on Mapping Class Groups}}, Princeton Math. Series \textbf{49}, Princeton University Press, 2012
\bibitem[F1]{F} G. Farkas, {\em{The global geometry of the moduli space of curves}},  Proceedings of Symposia in Pure Mathematics \textbf{80} (2009), 125--147.
\bibitem[F2]{F2} G. Farkas, {\em{Koszul divisors on moduli spaces of
curves}}, American Journal of Math. \textbf{131} (2009),
819--869.    
\bibitem[FJP]{FJP} G. Farkas, D. Jensen and S. Payne, {\em{The Kodaira dimension of $\mm_{22}$ and $\mm_{23}$}}, Cambridge Journal of Math. \textbf{13} (2025), 431--607.
\bibitem[FP]{FP} G. Farkas and M. Popa, {\em{Effective divisors on
$\mm_g$, curves on $K3$ surfaces and the Slope Conjecture}}, Journal
of Algebraic Geometry \textbf{14} (2005), 151--174.
\bibitem[FV]{FV} G. Farkas and A. Verra, {\em{The moduli space of curves of genus $16$ is uniruled}}, arxiv:2610.12364.
\bibitem[H]{H} J. Harris, {\em{On the Kodaira dimension of the
moduli space of curves II: The even genus case}}, Inventiones Math.
\textbf{75} (1984), 437--466.
\bibitem[HMo1]{HMo} J. Harris and I. Morrison, {\em{Slopes of
effective divisors on the moduli space of curves}}, Inventiones Math.
\textbf{99} (1990), 321--355.
\bibitem[HMo2]{HMo2} J. Harris and I. Morrison, {\em{Moduli of curves}}, Graduate Texts in Mathematics 187, Springer.
\bibitem[HMu]{HM} J. Harris and D. Mumford, {\em{On the Kodaira
dimension of $\mm_g$}}, Inventiones Math. \textbf{67} (1982), 23--88.
\bibitem[HT]{HT} J.-M. Hwang and W.-K. To, {\em{Volumes of complex analytic subvarieties of Hermitian symmetric spaces}}, American Journal of Math. \textbf{124} (2002), 1221--1246.
\bibitem[LL]{LL} A. Landesman and D. Litt, {\em{Geometric local systems on very general curves and isomonodromy}}, Journal of the American Math. Soc. \textbf{37} (2024), 683--729.    
\bibitem[LM]{LM} R. Lazarsfeld and O. Martin, {\em{Measures of association between algebraic varieties}}, Selecta Math. \textbf{29} (2023), Article 46.
\bibitem[Ser1]{Ser} E. Sernesi, {\em{L'unirazionalit\'a della
variet\' a dei moduli delle curve di genere $12$}}, Annali della Scuola Normale
Superiore di Pisa \textbf{8} (1981), 405--439.
\bibitem[Ser2]{Ser2} E. Sernesi, {\em{General curves on algebraic surfaces}}, Journal reine und angewandte Math. \textbf{700} (2015), 209--233.
\bibitem[Sev]{Sev} F. Severi, {\em{Sulla classificazione delle curve algebriche e sul
teorema d'esistenza di Riemann}}, Rendiconti della Reale Accademia Naz. Lincei \textbf{24} (1915),
877--888.
\bibitem[Ve]{Ve} A. Verra, {\em{The unirationality of the moduli
space of curves of genus $\leq 14$}}, Compositio Mathematica \textbf{141}
(2005), 1425--1444.
\bibitem[Vi]{Vi} E. Viehweg, {\em{Arakelov inequalities}}, Surveys in Differential Geometry \textbf{13} (2009), 245--275.
\bibitem[Wei]{Wei} R. Weissauer, {\em{Untervariet\"aten der Siegelschen Modulmannigfaltigkeiten von allgemeinem Typ}}, Math. Annalen \textbf{275} (1986), 207--220. 

\end{thebibliography}
\end{document}